\pdfoutput=1
\documentclass[12pt]{amsart}
\usepackage{amsmath,amssymb}
\usepackage[hidelinks]{hyperref}
\usepackage{float}
\usepackage{geometry}
\usepackage{graphicx}
\usepackage{tikz}
\usepackage{tikz-cd}
\usepackage{multicol}
\usepackage{siunitx}
\usetikzlibrary{decorations.pathreplacing}
\usetikzlibrary{patterns,backgrounds,arrows.meta}
\usepackage{hhline}
\usepackage{mathrsfs}
\usepackage{listings}
\usepackage{xcolor}

\definecolor{codegray}{gray}{0.95}
\definecolor{codecomment}{gray}{0.45}
\definecolor{codekeyword}{RGB}{0, 70, 140}
\definecolor{codestring}{RGB}{140, 70, 20}

\usepackage{longtable}
\lstdefinestyle{pythonstyle}{
    language=Python,
    backgroundcolor=\color{codegray},
    basicstyle=\ttfamily\small,
    keywordstyle=\color{codekeyword},
    commentstyle=\color{codecomment}\itshape,
    stringstyle=\color{codestring},
    numbers=left,
    numberstyle=\tiny\color{gray},
    numbersep=10pt,
    frame=single,
    rulecolor=\color{gray!40},
    framesep=5pt,
    breaklines=true,
    breakatwhitespace=false,
    showstringspaces=false,
    keepspaces=true,
    tabsize=4,
    captionpos=b,
    xleftmargin=2em,
    framexleftmargin=1.5em
}
\numberwithin{equation}{section}

\newtheorem{theorem}{Theorem}[section]
\newtheorem{lemma}[theorem]{Lemma}
\newtheorem{proposition}[theorem]{Proposition}
\newtheorem{corollary}[theorem]{Corollary}

\newtheorem{definition}[theorem]{Definition}
\newtheorem{remark}{Remark}

\newtheorem{conjecture}{Conjecture}
\newtheorem{question}{Question}

\title{Y-Frieze Patterns of Type $A_r$: Structure, Bounds, and Classification}

\author{Taiki Resnick}
\address{Department of Mathematics\\
Faculty of Science and Engineering\\
Waseda University\\
3-4-1 Okubo, Shinjuku-ku, Tokyo, 169-8555, Japan}
\email{resnick.taiki@akane.waseda.jp}

\date{December 26, 2026}


\begin{document}

\maketitle

\begin{abstract}
We study closed Y-frieze patterns of Dynkin type $A_r$ and their relation to Coxeter frieze patterns over
$\mathbb{R}_{>0}$. We derive structural identities linking adjacent columns, showing that each column imposes
explicit constraints on neighboring data and yields local bounds on entries.

These results are applied to classify arithmetic Y-frieze patterns of small width. Combining the derived
bounds with explicit computations, we classify all cases for $r \leq 5$, confirming a conjecture of A.~de St.~Germain.

We also examine the natural map from Coxeter to Y-frieze patterns, proving that surjectivity implies
injectivity in even rank and establishing constraints on preimage size in odd rank. Finally, we propose a
conjectural reversibility property for column extension, which would resolve the correspondence problem
between the two types of frieze patterns.
\end{abstract}

\section{Introduction}

One of the earliest systematic studies of frieze patterns appears in the work
of Coxeter \cite{Cox}, followed by the work of Conway and Coxeter on
triangulated polygons and frieze patterns \cite{CCa,CCb}. Classical frieze
patterns are arrays of numbers satisfying a local unimodular relation, and
exhibit remarkable properties such as positivity, integrality, and
periodicity.

With the development of Lie algebra theory, the study of frieze patterns has
evolved significantly. In particular, the notion of \emph{frieze
sequences}, introduced in \cite{KS}, established a connection between frieze
patterns and arbitrary symmetrizable generalized Cartan matrices. This
perspective relates frieze patterns to the combinatorics of Dynkin diagrams
and provides a natural link to other structures arising in Lie theory.

A further development came with the introduction of cluster algebras by
Fomin and Zelevinsky \cite{FZ1,FZ2}. From the cluster-algebraic viewpoint,
the local unimodular relation defining a classical frieze is closely related
to an exchange relation. In particular, several characteristic features of
classical friezes can be understood in the broader framework of cluster
algebras; see, for example, \cite{ARS,SMG}. In type $A$, this connection is
particularly concrete, with cluster variables and clusters related to
diagonals and triangulations of polygons. This construction was subsequently
extended to marked surfaces, providing a geometric framework for cluster
algebras beyond the polygonal case \cite{FST}.

These connections have led to a variety of generalizations of classical
frieze patterns. In particular, $2$-friezes are related to the cluster
structure of the space of polygons \cite{MOT}, while generalized friezes
have been constructed using cluster categories and modified
Caldero--Chapoton maps \cite{HJ1,HJ2}. Frieze patterns with coefficients
provide a framework incorporating coefficients into the frieze structure
\cite{CHJ}. Arithmetic questions have also played an important role,
including the study of frieze patterns over the integers and other subsets
of the complex numbers \cite{CH}, as well as enumeration problems for
positive integral friezes in Dynkin type $D_n$ \cite{FP}. These developments
illustrate the connections between frieze patterns, cluster algebras,
representation theory, geometry, and arithmetic.

Extending the framework of cluster algebras, a related system known as
\emph{$Y$-systems} was introduced in the study of integrable systems and
mathematical physics. $Y$-systems are systems of birational recurrence
relations associated with Dynkin diagrams. Fomin and Zelevinsky established
the periodicity of finite-type $Y$-systems and related this phenomenon to
generalized associahedra \cite{FZY}. Subsequent work placed the periodicity
of $Y$-systems in a broader representation-theoretic and categorical
setting; in particular, Keller proved the periodicity conjecture for pairs
of Dynkin diagrams using cluster categories \cite{Keller}. Thus, $Y$-systems
provide another setting in which the combinatorics of Dynkin diagrams and
cluster algebras gives rise to strong structural and periodicity properties.

The interaction between frieze patterns and $Y$-systems led to the notion
of \emph{$Y$-frieze patterns}. A.~de~St.~Germain introduced $Y$-friezes in
\cite{dSG1,dSG2}, where $Y$-systems are applied to frieze patterns and the
local diamond relations are replaced by relations of $Y$-system type. In
these works, several properties of $Y$-friezes are established by analyzing
their cluster structure over an abstract semiring $S$. Thus, $Y$-friezes
combine the local recursive structure familiar from classical friezes with
the recurrence relations underlying $Y$-systems.

More recently, frieze patterns have been studied not only as numerical
arrays but also as geometric and algebraic objects. Frieze varieties
associated with acyclic quivers relate frieze structures to the
finite--tame--wild trichotomy for quivers \cite{LLMSS}, while friezes of
cluster algebras of geometric type lead to the study of frieze points and
their Lie-theoretic properties \cite{dSGHL}. These developments place
frieze-type recurrences within a broad interaction among cluster algebras,
representation theory, algebraic geometry, and arithmetic.

The present paper lies within this broader framework, but focuses on a
concrete arithmetic problem for $Y$-friezes of Dynkin type $A_r$. Rather than
developing a general cluster-algebraic construction, we work directly with
the $Y$-diamond rule and derive structural identities and effective bounds.
These results are then used to investigate the correspondence between
arithmetic $Y$-friezes and classical Coxeter friezes.

The following definition was introduced in \cite{dSG1}.

\begin{definition}[\cite{dSG1}, Definition~2.3]\label{def:yfrieze}
  Let $A = (a_{i,j})$ be an $r \times r$ symmetrizable generalized Cartan matrix.
  A Y-frieze pattern associated with $A$ is a map
  $f : [1,r] \times \mathbb{Z}_{\ge 0} \to \mathbb{Z}_{>0}$ satisfying
  \begin{equation}
    f(i,m) f(i,m+1)
    =
    \prod_{j=i+1}^{r} (1+f(j,m))^{-a_{j,i}}
    \prod_{j=1}^{i-1} (1+f(j,m+1))^{-a_{j,i}}
  \end{equation}
  for every $(i,m) \in [1,r] \times \mathbb{Z}_{\ge 0}$, where $[1,r]=\{1,\dots,r\}$.
\end{definition}

Coxeter frieze patterns were introduced earlier, and a similar construction can be defined in that setting.
\begin{definition}[\cite{ARS}, Section~3]\label{def:genfrieze}
  Let $A = (a_{i,j})$ be an $r \times r$ symmetrizable generalized Cartan matrix.
  A Coxeter frieze pattern associated with $A$ is a map
  \begin{equation*}
    f : [1,r] \times \mathbb{Z}_{\ge 0} \to \mathbb{Z}_{>0}
  \end{equation*}
  satisfying
  \begin{equation}
    f(i,m)\, f(i,m+1)
    =
    1
    +
    \prod_{j=i+1}^{r} f(j,m)^{-a_{j,i}}
    \prod_{j=1}^{i-1} f(j,m+1)^{-a_{j,i}}
  \end{equation}
  for all $(i,m) \in [1,r] \times \mathbb{Z}_{\ge 0}$, where $[1,r]=\{1,\dots,r\}$.
\end{definition}

Throughout this paper, we restrict our attention to Y-frieze patterns generated by the quiver of Dynkin type $A_{r}$, shown below.

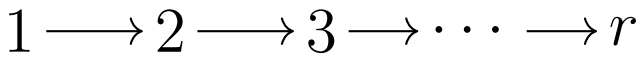
\begin{figure}[H]
  \begin{center}
  \begin{tikzpicture}[
    every node/.style={inner sep=2pt},
    ->,
    line width=0.4pt
  ]
    \node (A1) at (1,0) {$1$};
    \node (A2) at (2,0) {$2$};
    \node (A3) at (3,0) {$3$};
    \node (A4) at (4,0) {$\cdots$};
    \node (A5) at (5,0) {$r$};

    \draw (A1) -- (A2);
    \draw (A2) -- (A3);
    \draw (A3) -- (A4);
    \draw (A4) -- (A5);
  \end{tikzpicture}
  \end{center}
  \caption{Quiver of Dynkin type $A_{r}$}
  \label{fig:DynkinA}
\end{figure}

This Dynkin diagram gives rise to the \emph{unimodular rule} for Coxeter frieze patterns, as observed in many works, including \cite{Cox}.
Similarly, an analogous rule follows from Definition~\ref{def:yfrieze} and has been discussed in the literature on Y-frieze patterns.

\begin{definition}\label{def:infyfrieze}
  An \emph{$S$-valued Y-frieze pattern} $\Gamma$ is a collection of elements of $S$
  (denoted by $b_{i,j} \in S$) arranged in the form illustrated below.

  \begin{figure}[H]
    \begin{center}
    \begin{tikzpicture}[x=1.2cm, y=0.7cm, font=\small]
      \def\rows{
        {$\cdots$, $0$, $0$, $0$, $0$, $0$, $0$, $\cdots$},
        {$\cdots$, $b_{1,0}$, $b_{1,1}$, $b_{1,2}$, $b_{1,3}$, $b_{1,4}$, $\cdots$},
        {$\cdots$, $b_{2,-1}$, $b_{2,0}$, $b_{2,1}$, $b_{2,2}$, $b_{2,3}$, $b_{2,4}$, $\cdots$},
        {$\cdots$, $b_{3,-1}$, $b_{3,0}$, $b_{3,1}$, $b_{3,2}$, $b_{3,3}$, $\cdots$},
        {,, $\vdots$, , $\vdots$, , $\vdots$},
      }
      \foreach \row [count=\i from 0] in \rows {
        \foreach \val [count=\j from 0] in \row {
          \ifx\val\empty
          \else
            \ifodd\i \node at ({\j + 0.5}, {-\i}) {\val};
            \else \node at ({\j}, {-\i}) {\val};
            \fi
          \fi
        }
      }
    \end{tikzpicture}
    \end{center}
    \caption{An $S$-valued Y-frieze pattern $\Gamma$}
    \label{fig:SvaluedYfriezePattern}
  \end{figure}

  These elements satisfy the following \emph{Y-diamond rule} for every
  $(i,j) \in \mathbb{Z}_{>0} \times \mathbb{Z}$:
 
  \begin{equation}\label{eq:byrule}
    b_{i,j}\, b_{i,j+1}
    =
    (1+b_{i+1,j})(1+b_{i-1,j+1}).
  \end{equation}

  The row consisting entirely of zeros is regarded as the \emph{zeroth row},
  that is, the row with index $i=0$.
\end{definition}

\begin{definition}\label{def:ryfrieze}
  Let $r \in \mathbb{Z}_{>0}$ be fixed.
  A Y-frieze pattern $\Gamma$ is said to be \emph{closed} if
  \[
    b_{r+1,j} = 0 \quad \text{for all } j \in \mathbb{Z}.
  \]
  In this case, we say that $\Gamma$ has \emph{width} $r$.
  Throughout this paper, such a Y-frieze pattern will be denoted by $\Gamma_r$.
\end{definition}

\begin{remark}
  In particular, if the frieze pattern is closed of width $r$ and $S = \mathbb{Z}_{>0}$, then,
  by setting
  \begin{equation*}
    f(i,m) = b_{i,m},
  \end{equation*}
  Definition~\ref{def:infyfrieze} coincides with Definition~\ref{def:yfrieze}.
\end{remark}

The two works of A.~de~St.~Germain establish several important properties of Y-frieze patterns.
Here we recall three of them.

\begin{theorem}[\cite{dSG2}, Theorem~1.4]\label{th:glref}
  If $\Gamma_{r}$ is a closed Y-frieze pattern of width $r$, then it is invariant under the glide symmetry
  \begin{equation}
    b_{i,j} = b_{r+1-i,j+i+1}.
  \end{equation}
  This symmetry also holds for arithmetic Y-frieze patterns (i.e.\ when $S=\mathbb{Z}_{>0}$), as illustrated below.

  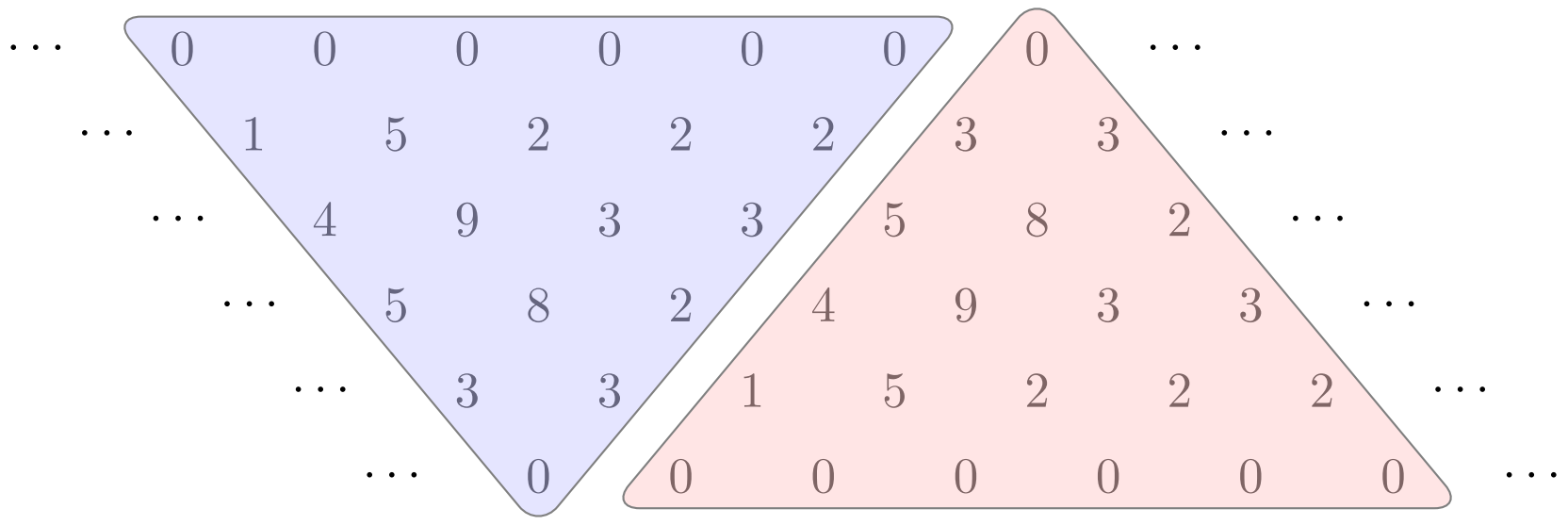
\begin{figure}[H]
    \begin{center}
    \begin{tikzpicture}[x=1.0cm, y=0.6cm, font=\footnotesize]

      \def\rows{
        {$\cdots$, $0$, $0$, $0$, $0$, $0$, $0$, $0$, $\cdots$},
        {$\cdots$, $1$, $5$, $2$, $2$, $2$, $3$, $3$, $\cdots$},
        {$\cdots$, $4$, $9$, $3$, $3$, $5$, $8$, $2$, $\cdots$},
        {$\cdots$, $5$, $8$, $2$, $4$, $9$, $3$, $3$, $\cdots$},
        {$\cdots$, $3$, $3$, $1$, $5$, $2$, $2$, $2$, $\cdots$},
        {$\cdots$, $0$, $0$, $0$, $0$, $0$, $0$, $0$, $\cdots$},
      }

      \foreach \row [count=\i from 0] in \rows {
        \foreach \val [count=\j from 0] in \row {
          \ifx\val\empty
          \else
            \node at ({\j + 0.5*\i}, {-\i}) {\val};
          \fi
        }
      }

      \draw[fill=blue!20, opacity=0.5, rounded corners=6pt]
        (0.5, 0.375) -- (3.5, -5.625) -- (6.5, 0.375) -- cycle;

      \draw[fill=red!20, opacity=0.5, rounded corners=6pt]
        (4, -5.375) -- (7, 0.625) -- (10, -5.375) -- cycle;

    \end{tikzpicture}
    \end{center}
    \caption{Glide symmetry of an arithmetic Y-frieze pattern}
    \label{fig:glidesymmetry}
\end{figure}
\end{theorem}

\begin{theorem}[\cite{dSG1}, Theorem~2.8]\label{th:pas}
  Let $A = (a_{i,j})$ be an $r \times r$ symmetrizable generalized Cartan matrix and let $S$ be a semiring.
  Denote by $\operatorname{Frieze}(A,S)$ the set of \emph{$S$-valued Coxeter frieze patterns}
  associated with $A$, and by $\operatorname{YFrieze}(A,S)$ the set of
  \emph{$S$-valued Y-frieze patterns} associated with $A$.
  Then there exists a well-defined map
  \begin{equation*}\label{eq:pas1}
    p_{A,S} \colon \operatorname{Frieze}(A,S) \longrightarrow \operatorname{YFrieze}(A,S)
  \end{equation*}
  given by
  \begin{equation*}\label{eq:pas2}
    \mathcal{F} \longmapsto p_{A,S}(\mathcal{F}) = \Gamma ,
  \end{equation*}
  where
  \begin{equation*}\label{eq:pasinside}
    p_{A,S}(\mathcal{F})(i,m)
    =
    \prod_{j=i+1}^{r} \mathcal{F}(j,m)^{-a_{j,i}}
    \prod_{j=1}^{i-1} \mathcal{F}(j,m+1)^{-a_{j,i}} .
  \end{equation*}
  Here $\mathcal{F}(i,j)$ denotes the $(i,j)$-entry of the frieze pattern
  $\mathcal{F} \in \operatorname{Frieze}(A,S)$.
\end{theorem}

\begin{remark}\label{nt:cartanA}
  For Dynkin type $A_{r}$, the associated $r \times r$ Cartan matrix is
  \begin{equation}\label{eq:cartanA}
    A =
    \begin{pmatrix}
      2 & -1 &  0 & \cdots & 0 \\
      -1 &  2 & -1 & \ddots & \vdots \\
      0 & -1 &  2 & \ddots & 0 \\
      \vdots & \ddots & \ddots & \ddots & -1 \\
      0 & \cdots & 0 & -1 & 2
    \end{pmatrix}.
  \end{equation}
  Henceforth, we denote this Cartan matrix by $A_{r}$.
\end{remark}

\begin{remark}\label{rm:pasinZ}
  Fix $r \ge 1$. By Theorem~\ref{th:pas}, for $A_{r}$ we have
  \begin{equation}\label{eq:pasinZ}
    p_{A_{r},S}(\mathcal{F})(i,m)
    =
    \mathcal{F}(i+1,m)\mathcal{F}(i-1,m+1).
  \end{equation}
\end{remark}

\begin{theorem}[\cite{dSG1}, Theorem~5.5]\label{th:finite}
Let $A$ be an indecomposable Cartan matrix of finite type.
Then the set of arithmetic Y-frieze patterns associated with $A$ is finite.
\end{theorem}

The results above suggest a close relationship between frieze patterns and Y-frieze patterns.
Motivated by this correspondence, de~St.~Germain proposed the following conjecture.

\begin{conjecture}[\cite{dSG1}, Introduction]\label{conj:pas}
  Fix $r$.
  \begin{enumerate}
    \item The map $p_{A_{r},\mathbb{Z}_{>0}}$ is surjective.
    \item If $r$ is even, then $p_{A_{r},\mathbb{Z}_{>0}}$ is bijective.
  \end{enumerate}
  In particular, every $\Gamma_r \in \operatorname{YFrieze}(A,S)$ arises from a Coxeter frieze pattern of width~$r$.
\end{conjecture}

This conjecture is shown to hold for Y-frieze patterns of width $r \le 5$, as will be demonstrated later in this paper.
For larger widths, a similar approach can be applied, although a more general framework would be desirable.
The conjecture highlights the central role of Coxeter frieze patterns in the study of Y-friezes
and motivates the investigations carried out in the subsequent sections.

Understanding the validity of this conjecture is a central motivation for the remainder of this paper.

\medskip

The structure of this paper is as follows. In Section~2, we study structural properties of Y-frieze patterns with positive
real entries, deriving identities relating adjacent columns and obtaining explicit identities that constrain and bound entries
using local data. In Section~3, we apply these results to the arithmetic setting and classify all Y-frieze patterns of small
width ($r \leq 5$) by combining the derived bounds with explicit computation. In Section~4, we investigate the map from Coxeter
frieze patterns to Y-frieze patterns, establishing injectivity properties and analyzing the consequences of surjectivity depending
on the parity of $r$, and analyzing the size of preimages. Finally, we propose a conjectural reversibility property for column 
extensions, which would lead to a complete understanding of the correspondence between Coxeter and Y-frieze patterns.

\section{Properties of Y-Frieze Patterns with Entries in \texorpdfstring{$\mathbb{R}_{>0}$}{R>0}}

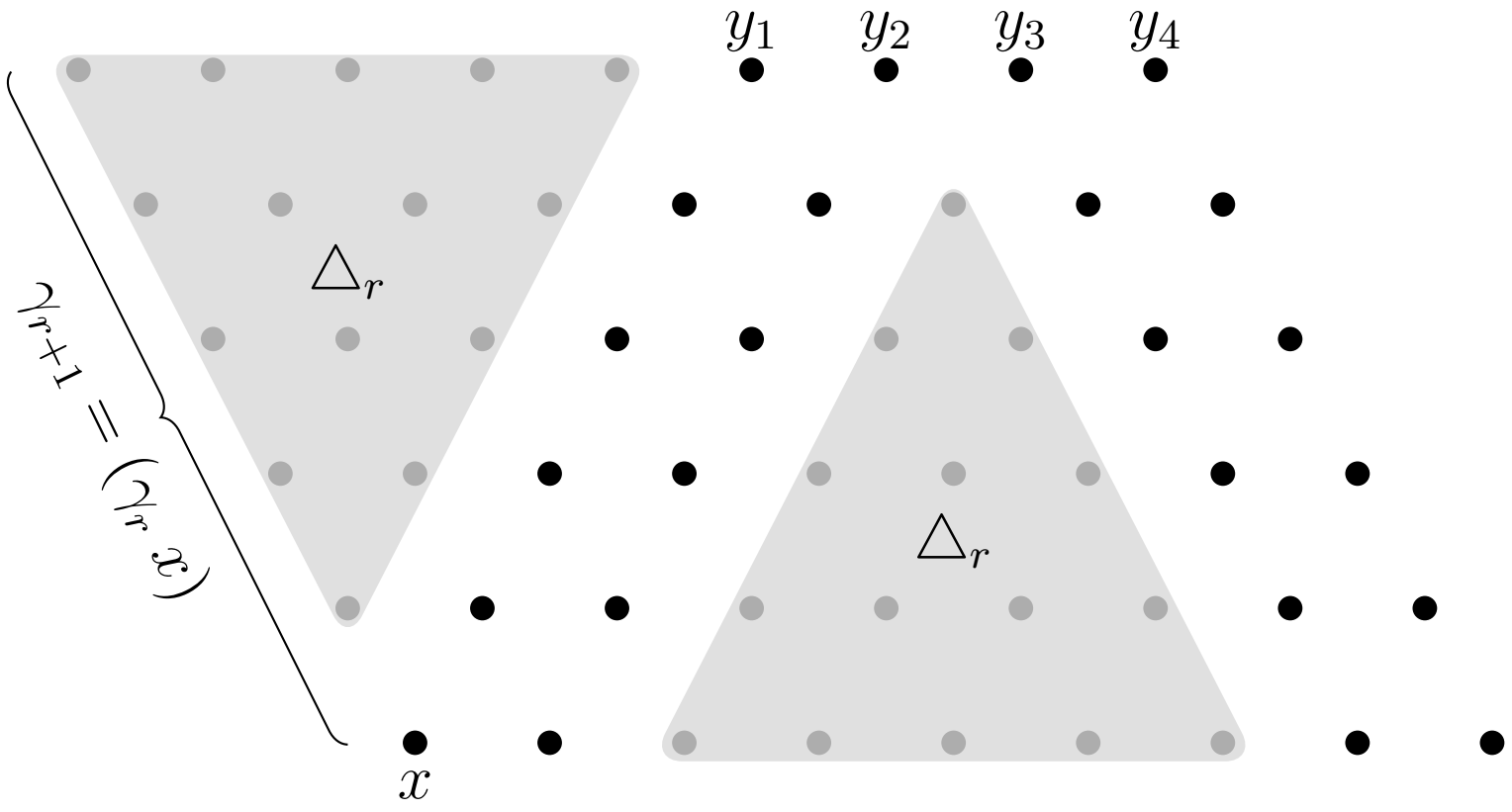
\begin{figure}[H]
  \begin{center}
  \begin{tikzpicture}[scale=0.9]
    \foreach \i in {0,...,5} {
      \foreach \j in {0,...,8} {
        \ifx\val\empty
        \else
          \node at ({\j + 0.5*\i}, {-\i}) {$\bullet$};
        \fi
      }
    }

    \fill[gray!30, opacity = 0.8, rounded corners=6pt]
      (-0.25,0.125) -- (4.25,0.125) -- (2,-4.25) -- cycle;
    \node at (2,-1.5) {$\triangle_{r}$};
    \fill[gray!30, opacity = 0.8, rounded corners=6pt]
      (4.25,-5.125) -- (8.75,-5.125) -- (6.5,-0.75) -- cycle;
    \node at (6.5,-3.5) {$\triangle_{r}$};
      
    \node at (2.5,-5.3) {$x$};
    \node at (5,0.3) {$y_{1}$};
    \node at (6,0.3) {$y_{2}$};
    \node at (7,0.3) {$y_{3}$};
    \node at (8,0.3) {$y_{4}$};

    \draw[decorate,decoration={brace,amplitude=4pt}]
      (2,-5) -- (-0.5,0)
      node[midway, rotate=296, below=4pt] {$\gamma_{r+1}=(\gamma_r\; x)$};
  \end{tikzpicture}
  \end{center}
  \caption{Structure of $\Gamma_{r+1}$ with initial column $\gamma_{r+1}$ and triangular domain $\triangle_{r}$.}
  \label{fig:r+1}
\end{figure}

Fix $r \ge 1$ and consider a closed Y-frieze pattern $\Gamma_{r+1}$, not necessarily arithmetic, whose entries are positive.
Let its first column be denoted by
\[
\gamma_{r+1} =
\begin{pmatrix}
\gamma_r & x
\end{pmatrix}.
\]
We denote by $\triangle_r$ the domain corresponding to the upper-left triangular section of the frieze.
By glide symmetry, this region uniquely determines the lower-right triangular section.
An illustration of this situation is given in Figure~\ref{fig:r+1}.

\begin{figure}[H]
  \begin{center}
  \begin{tikzpicture}[scale=0.9]
    \foreach \i in {0,...,4} {
      \foreach \j in {0,...,7} {
        \ifx\val\empty
        \else
          \node at ({\j + 0.5*\i}, {-\i}) {$\bullet$};
        \fi
      }
    }

    \fill[gray!30, opacity = 0.8, rounded corners=6pt]
      (-0.25,0.125) -- (4.25,0.125) -- (2,-4.25) -- cycle;
    \node at (2,-1.5) {$\triangle_{r}$};
    \fill[gray!30, opacity = 0.8, rounded corners=6pt]
      (3.75,-4.125) -- (8.25,-4.125) -- (6,0.25) -- cycle;
    \node at (6,-2.5) {$\triangle_{r}$};
      
    \node at (5,0.4) {$y'_{1}$};
    \node at (6,0.4) {$y'_{2}$};
    \node at (7,0.4) {$y'_{3}$};

    \draw[decorate,decoration={brace,amplitude=2pt}]
      (1.5,-4) -- (-0.5,0)
      node[midway, rotate=296, below=4pt] {$\gamma_{r}$};
  \end{tikzpicture}
  \end{center}
  \caption{Structure of $\Gamma_{r}$ with initial column $\gamma_{r}$ and triangular domain $\triangle_{r}$.}
  \label{fig:r}
\end{figure}
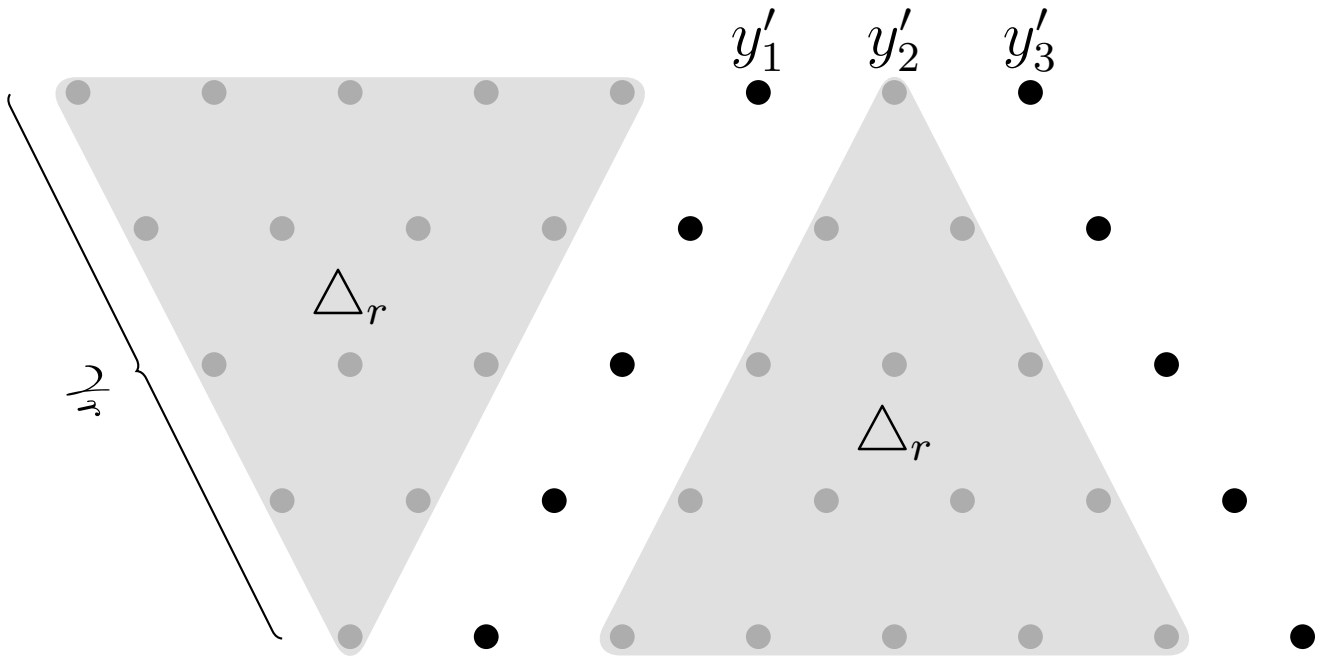

A closed Y-frieze pattern is uniquely determined by any one of its columns via \emph{horizontal knitting}, introduced in~\cite[1.3]{dSG2}.
Now consider the Y-frieze pattern $\Gamma_r$ generated by the column $\gamma_r$.
Then $\Gamma_r$ consists of two congruent triangular regions $\triangle_r$, as illustrated in Figure~\ref{fig:r}, together with a single diagonal between them.

  Fix $r \ge 1$. Consider Figure~\ref{fig:r+1}, and denote by
  \begin{equation}\label{eq:beta,tildebeta}
    (\beta_{i})_{i \in [1,r+1]} \quad \text{and} \quad (\tilde{\beta}_{i})_{i \in [1,r+1]}
  \end{equation}
  the values associated with the entries on the two diagonals lying between the two triangular domains $\triangle_{r+1}$, where $i$ denotes the row index.
  The sequence $(\beta_i)_{i \in [1,r]}$ corresponds to the left-hand diagonal, while $(\tilde{\beta}_i)_{i \in [1,r+1]}$ corresponds to the right-hand diagonal.

  Likewise, in Figure~\ref{fig:r}, denote by
  \begin{equation}\label{eq:alpha}
    (\alpha_{i})_{i \in [1,r]}
  \end{equation}
  the values associated with the entries on the diagonal lying between the two triangular domains $\triangle_r$.

  Applying the \emph{Y-diamond rule} to Figure~\ref{fig:r+1}, we obtain
  \begin{equation*}
    \frac{\beta_i}{\beta_{i+1}+1}
    =
    \frac{b_{i-1,\,r-i+2}+1}{b_{i,\,r-i+1}} .
  \end{equation*}

  Applying the \emph{Y-diamond rule} once more, now to Figure~\ref{fig:r}, yields
  \begin{equation*}
    \frac{b_{i-1,\,r-i+2}+1}{b_{i,\,r-i+1}}
    =
    \frac{\alpha_i}{\alpha_{i+1}+1} .
  \end{equation*}

  The boundary condition implies $\alpha_0 = \alpha_{r+1} = 0$. Combining these equalities gives
  \begin{equation}\label{eq:betaalpha}
    \frac{\beta_i}{\beta_{i+1}+1}
    =
    \frac{\alpha_i}{\alpha_{i+1}+1} .
  \end{equation}

  Similarly,
  \begin{align}\label{eq:betatildealpha}
    \frac{\tilde{\beta}_{i}+1}{\tilde{\beta}_{i+1}}
    &= \frac{b_{r-i+1,\,1}}{b_{r-i,\,1}+1} \nonumber\\
    &= \frac{\alpha_{i-1}+1}{\alpha_i}.
  \end{align}

Using the identity above, we derive a formula for the ratio of consecutive entries in a diagonal column. Recall that the \emph{Y-diamond rule} is given by
\begin{equation*}
b_{i,j}b_{i,j+1}
= (1+b_{i+1,j})(1+b_{i-1,j+1})
\Longleftrightarrow
\frac{b_{i,j}}{1+b_{i+1,j}}
=
\frac{1+b_{i-1,j+1}}{b_{i,j+1}}.
\end{equation*}
Thus, the \emph{Y-diamond rule} provides an identity relating the ratios of consecutive entries in two adjacent diagonal columns.

In this section, we investigate properties of Y-frieze patterns arising from these ratios of consecutive entries.

\begin{lemma}\label{form:eqbeta,tildebeta}
  Let the number of rows $r \ge 2$. The quantities $\beta_i$ and $\tilde{\beta}_i$ satisfy the following identities, where $g_{r} = y'_{2}$ denotes the last entry of the column $\gamma_r$:
  \begin{equation}\label{form:eqbeta}
    \beta_i
    = \alpha_{i}\left(1 + x \prod_{k=i+1}^{r}\frac{\alpha_{k}}{\alpha_{k}+1}\right),
    \qquad i \in [1,r],
  \end{equation}
  \begin{equation}\label{form:tildeeqbeta}
    \tilde{\beta}_{i}
    = \alpha_{i-1}\left(1 + \frac{g_{r}+1}{x}\prod_{k=1}^{i-2}\frac{\alpha_{k}}{\alpha_{k}+1}\right),
    \qquad i \in [2,r+1].
  \end{equation}

  \begin{proof}
    We prove~\eqref{form:eqbeta} by induction on $i$ in the decreasing order
    $i=r,r-1,\dots,1$.

    For the base case $i=r$, recall from Figures~\ref{fig:r+1} and \ref{fig:r} that
    $\alpha_{r+1}=0$ and $\beta_{r+1}=x$. Hence, the \emph{Y-diamond rule} implies
    \begin{align*}
      \beta_{r}
      &= \frac{\alpha_{r}}{\alpha_{r+1}+1}(\beta_{r+1}+1) \\
      &= \alpha_{r}(1+x),
    \end{align*}
    which agrees with~\eqref{form:eqbeta}.

    Assume that~\eqref{form:eqbeta} holds for all indices $i \ge i_{0}$,
    where $i_{0}\in[2,r]$.
    Then, for $i=i_{0}-1$, \eqref{eq:betaalpha} and the assumption given by induction gives
    \begin{align*}
      \beta_{i_0-1}
      &= \frac{\alpha_{i_{0}-1}}{\alpha_{i_{0}}+1}(\beta_{i_{0}}+1) \\
      &= \frac{\alpha_{i_{0}-1}}{\alpha_{i_{0}}+1}
        \left(1+\alpha_{i_{0}}\left(1+x\prod_{k=i_{0}+1}^{r}
        \frac{\alpha_{k}}{\alpha_{k}+1}\right)\right) \\
      &= \alpha_{i_{0}-1}
        \left(1 + x\prod_{k=i_{0}}^{r}\frac{\alpha_{k}}{\alpha_{k}+1}\right),
    \end{align*}
    which completes the induction.

    The proof of~\eqref{form:tildeeqbeta} is analogous.
    In this case, the induction proceeds in the forward direction
    $i=2,3,\dots,r+1$, and we use the facts from Figures~\ref{fig:r+1} and \ref{fig:r}
    that $\alpha_{0}=0$ and $\tilde{\beta}_{1}=\frac{g_{r}+1}{x}$.
  \end{proof}
\end{lemma}

Using Lemma~\ref{form:eqbeta,tildebeta}, we obtain the following identity.

\begin{theorem}\label{prop:P=gamma+1}
  Let
  \begin{equation}\label{eq:P}
    P = \prod_{k=1}^{r}\frac{\alpha_{k}+1}{\alpha_{k}}.
  \end{equation}
  Then
  \begin{equation}\label{eq:P=gamma+1}
    P = g_{r} + 1.
  \end{equation}

  \begin{proof}
    From Lemma~\ref{form:eqbeta,tildebeta}, we have
    \begin{align}\label{eq:betatildabeta}
  \beta_i \tilde{\beta}_i
  &= \alpha_i\!\left(
       1 + x\prod_{k=i+1}^{r}\frac{\alpha_k}{\alpha_k+1}
     \right)
     \alpha_{i-1}\!\left(
       1 + \frac{g_r+1}{x}
       \prod_{k=1}^{i-2}\frac{\alpha_k}{\alpha_k+1}
     \right)
     \nonumber\\
  &= \alpha_i\alpha_{i-1}
     \Bigg(
       1
       + x\prod_{k=i+1}^{r}\frac{\alpha_k}{\alpha_k+1}
       + \frac{g_r+1}{x}
         \prod_{k=1}^{i-2}\frac{\alpha_k}{\alpha_k+1}
       \nonumber\\[-2pt]
  &\qquad
       + (g_r+1)
         \prod_{k=i+1}^{r}\frac{\alpha_k}{\alpha_k+1}
         \prod_{k=1}^{i-2}\frac{\alpha_k}{\alpha_k+1}
     \Bigg).
\end{align}

    Using the definition of $P$ in~\eqref{eq:P}, the last term becomes
    \[
      (g_r+1)
      \frac{(\alpha_i+1)(\alpha_{i-1}+1)}{\alpha_i\alpha_{i-1}}
      \frac{1}{P}.
    \]

    On the other hand,
    \begin{align*}
  (1+\beta_{i-1})(1+\tilde{\beta}_{i+1})
  &= \left(1+\alpha_{i-1}\!\left(
       1+x\prod_{k=i}^{r}\frac{\alpha_k}{\alpha_k+1}
     \right)\right)
     \nonumber\\
  &\quad\times
     \left(1+\alpha_i\!\left(
       1+\frac{g_r+1}{x}
       \prod_{k=1}^{i-1}\frac{\alpha_k}{\alpha_k+1}
     \right)\right).
\end{align*}

Upon expanding and simplifying, and using~\eqref{eq:betatildabeta}, we obtain
    \[
      (1+\beta_{i-1})(1+\tilde{\beta}_{i+1})
      =
      (1+\alpha_i+\alpha_{i-1})
      + \beta_i\tilde{\beta}_i
      - (1+\alpha_i+\alpha_{i-1})\frac{g_r+1}{P}.
    \]

    Therefore, by the \emph{Y-diamond rule},
    \begin{align*}
      0
      &= (1+\beta_{i-1})(1+\tilde{\beta}_{i+1}) - \beta_i\tilde{\beta}_i \\
      &= (1+\alpha_i+\alpha_{i-1})\!\left(1-\frac{g_r+1}{P}\right).
    \end{align*}

    Since $(1+\alpha_i+\alpha_{i-1})>0$, it follows that
    \[
      1-\frac{g_r+1}{P}=0,
    \]
    and hence
    \[
      P=g_r+1.
    \]
    This completes the proof.
  \end{proof}
\end{theorem}

\begin{remark}\label{rm:P=lastentry}
Recall Theorem~\ref{th:glref}, which states that every Y-frieze pattern $\Gamma$ admits glide symmetry.
By this symmetry, the product of the entries in the $i$-th column of $\Gamma$, defined analogously to~\eqref{eq:P} and denoted by $P_{\Gamma,i}$, determines the value of the final entry in the $(i+1)$-st column.

In particular, for any Y-frieze pattern with row number $r\geq 1$, the entries of each column satisfy
\begin{equation*}
\prod_{i=1}^r \frac{b_{i,j}+1}{b_{i,j}}
= b_{r,j+1} + 1,
\end{equation*}
where the column index $j+1$ is taken modulo $r+3$.
That is, the product of the quantities $(b_{i,j}+1)/b_{i,j}$ over the entries in the $j$-th column equals one plus the final entry of the subsequent column.
\end{remark}

\section{Arithmetic Y-frieze patterns of widths 1 to 5}

In this section, we briefly describe the construction of arithmetic Y-frieze patterns of width $r$ for $r\leq 5$, namely,

$$
\Gamma_r \in \operatorname{YFrieze}(A_r,\mathbb{Z}_{>0}),
$$
and present a complete classification of all such Y-frieze patterns.

The classification relies essentially on Theorem~\ref{prop:P=gamma+1}, which allows us to derive \emph{a priori} bounds for each entry of an arbitrary column $\gamma_r$ of a Y-frieze pattern of width $r$.

As a first step, we derive an explicit formula for the entries of the second column, i.e., the column immediately to the right of the initial column, in terms of the entries of the initial column. This formula follows from Theorem~\ref{prop:P=gamma+1} together with Remark~\ref{rm:P=lastentry}.

Assume that the initial column $g$ of a Y-frieze pattern $\Gamma_{r}$ is given by
\begin{equation}
  g = \begin{pmatrix} g_{1} & g_{2} & \cdots & g_{r} \end{pmatrix},
\end{equation}
and denote the second column $h$ of the same Y-frieze pattern by
\begin{equation}
  h = \begin{pmatrix} h_{1} & h_{2} & \cdots & h_{r} \end{pmatrix}.
\end{equation}
We impose the boundary conditions
\[
g_{0}=g_{r+1}=h_{0}=h_{r+1}=0.
\]

\begin{lemma}\label{form:nextRow}
  For each $i \in [1,r]$, the entries of the second column satisfy
  \begin{equation}\label{eq:nextRow}
    h_i
    =
    (g_{i+1}+1)\!\left(\prod_{k=1}^{i}\frac{g_k+1}{g_k}-1\right).
  \end{equation}

  \begin{proof}
    We prove the identity by downward induction on $i=[r,1]$.

    \emph{Base case ($i=r$).}
    Using the condition $g_{r+1}=0$, we obtain
    \begin{align*}
      h_r
      &= (g_{r+1}+1)(P_{\Gamma_{r},1}-1) \\
      &= P_{\Gamma_{r},1}-1,
    \end{align*}
    which holds by Theorem~\ref{prop:P=gamma+1}.

    \emph{Inductive step.}
    Assume that the identity holds for all indices $i \ge i_0$, where $i_0 \in [2,r]$.
    For $i=i_0-1$, the \emph{Y-diamond rule} gives
    \begin{align*}
      h_{i_0-1}
      &= \frac{g_{i_0} h_{i_0}}{g_{i_0+1}+1} - 1 \\
      &= \frac{g_{i_0}(g_{i_0+1}+1)
        \left(\prod_{k=1}^{i_0}\frac{g_k+1}{g_k}-1\right)}{g_{i_0+1}+1} - 1 \\
      &= g_{i_0}\!\left(\prod_{k=1}^{i_0}\frac{g_k+1}{g_k}-1\right) - 1 \\
      &= (g_{i_0}+1)\prod_{k=1}^{i_0-1}\frac{g_k+1}{g_k} - (g_{i_0}+1) \\
      &= (g_{i_0}+1)\!
        \left(\prod_{k=1}^{i_0-1}\frac{g_k+1}{g_k}-1\right),
    \end{align*}
    which is precisely the desired identity for $h_{i_0-1}$.

    \smallskip
    This completes the induction and hence the proof.
  \end{proof}
\end{lemma}

We present the case $r=5$; the classifications for $r<5$ can be derived analogously.

\begin{lemma}\label{lm:maxf1f5}
For any column $\gamma_r = g = \begin{pmatrix} g_{1} & g_{2} & g_{3} & g_{4} & g_{5} \end{pmatrix}$, we have
$g_{1} \le 31$ and $g_{5} \le 31$, respectively.
\begin{proof}
Assume, for contradiction, that $g_{1} \ge 32$.
Recall that all entries of the subsequent column $h$ are positive integers.
Applying Lemma~\ref{form:nextRow}, we obtain the following inequalities:
\begin{align*}
  h_{1} &\le (g_{2}+1)\!\left(\frac{33}{32}-1\right),
  \qquad \therefore\ g_{2} \ge 31, \\
  h_{2} &\le (g_{3}+1)\!\left(\frac{33}{31}-1\right),
  \qquad \therefore\ g_{3} \ge 15, \\
  h_{3} &\le (g_{4}+1)\!\left(\frac{528}{465}-1\right),
  \qquad \therefore\ g_{4} \ge 7, \\
  h_{4} &\le (g_{5}+1)\!\left(\frac{4224}{3255}-1\right),
  \qquad \therefore\ g_{5} \ge 3, \\
  h_{5} &\le (g_{6}+1)\!\left(\frac{16896}{9765}-1\right),
  \qquad \therefore\ g_{6} \ge 1.
\end{align*}
This contradicts the condition $g_{6}=0$.
Hence we must have $g_{1} \le 31$.

Since the horizontal reflection of a Y-frieze pattern is again a Y-frieze pattern,
the same argument shows that $g_{5} \le 31$.
\end{proof}
\end{lemma}

\begin{lemma}\label{lm:maxf2f3f4}
The following upper bounds hold:
\begin{align*}
  g_{2} &\le 480, \\
  g_{3} &\le 3367, \\
  g_{4} &\le 480.
\end{align*}

\begin{proof}
By Lemma~\ref{lm:maxf1f5}, we have
\begin{align*}
  h_{4}
  &= (g_{5}+1)\!\left(\prod_{k=1}^{4}\frac{g_k+1}{g_k}-1\right) \\
  &\le 32\left(2^{4}-1\right) \\
  &= 480.
\end{align*}
Additionally,
\begin{align*}
  h_{3}
  &= (g_{4}+1)\!\left(\prod_{k=1}^{3}\frac{g_k+1}{g_k}-1\right) \\
  &\le 481\left(2^{3}-1\right) \\
  &= 3367.
\end{align*}

Since the horizontal reflection of a Y-frieze pattern is again a Y-frieze pattern,
we also yield
\[
  h_{2} \le 480.
\]

Since the same estimates apply to the successor of any column of the closed Y-frieze, we may apply
them to the column immediately preceding $g$. Hence the same bounds hold for $g$ itself.

This completes the proof.
\end{proof}
\end{lemma}

\begin{remark}
  By applying the same arguments as in Lemma~\ref{lm:maxf1f5} and Lemma~\ref{lm:maxf2f3f4}
  to Y-frieze patterns of widths under \(5\), we obtain the following explicit upper bounds.

  For \(r=1\), the entries satisfy
  \begin{align*}
    g_{1} &\le 1.
  \end{align*}

  For \(r=2\), the entries satisfy
  \begin{align*}
    g_{1} &\le 3, \\
    g_{2} &\le 3.
  \end{align*}

  For \(r=3\), the entries satisfy
  \begin{align*}
    g_{1} &\le 7, \\
    g_{2} &\le 24, \\
    g_{3} &\le 7.
  \end{align*}

  For \(r=4\), the entries satisfy
  \begin{align*}
    g_{1} &\le 15, \\
    g_{2} &\le 112, \\
    g_{3} &\le 112, \\
    g_{4} &\le 15.
  \end{align*}
\end{remark}

This verification shows that it is possible to derive upper bounds for all entries in a column of a Y-frieze pattern using only the information contained in that column.

We use the term \emph{quiddity sequence} for the first row of a Coxeter frieze pattern.

Using Lemmas~\ref{lm:maxf1f5} and~\ref{lm:maxf2f3f4}, together with a computer program, we obtain all possible columns of \(Y\)-frieze patterns of the corresponding widths. The complete list of possible first columns is provided in Appendix A, along with the quiddity sequences that generate them.

For $r=5$, the computation gives 120 possible columns; the complete list is given in Appendix A. The Python implementation used for this computation is provided in Appendix B.

\begin{corollary}\label{cor:rle5}
Conjecture~\ref{conj:pas} holds for $r \le 5$.
\end{corollary}

\begin{proof}

By constructing arithmetic $Y$-frieze patterns as described in
Appendix~A, we can explicitly obtain the corresponding Coxeter
frieze patterns with the same number of rows. For example, the
$Y$-frieze pattern generated from the column
\[
\begin{pmatrix}
1 & 1 & 2 & 3 & 4
\end{pmatrix}
\]
is shown in Figure~\ref{fig:exampleY}.

\begin{figure}[H]
\centering
\begin{tikzpicture}[x=0.9cm, y=0.65cm, font=\footnotesize]

  \def\rows{
    {$\cdots$, $0$, $0$, $0$, $0$, $0$, $0$, $0$, $0$, $0$, $\cdots$},
    {$\cdots$, $1$, $2$, $5$, $3$, $3$, $1$, $4$, $9$, $1$, $\cdots$},
    {$\cdots$, $1$, $9$, $14$, $8$, $2$, $3$, $35$, $8$, $1$, $\cdots$},
    {$\cdots$, $2$, $20$, $27$, $3$, $2$, $20$, $27$, $3$, $2$, $\cdots$},
    {$\cdots$, $3$, $35$, $8$, $1$, $9$, $14$, $8$, $2$, $3$, $\cdots$},
    {$\cdots$, $4$, $9$, $1$, $2$, $5$, $3$, $3$, $1$, $4$, $\cdots$},
    {$\cdots$, $0$, $0$, $0$, $0$, $0$, $0$, $0$, $0$, $0$, $\cdots$},
  }

  \foreach \row [count=\i from 0] in \rows {
    \foreach \val [count=\j from 0] in \row {
      \ifx\val\empty
      \else
        \node at ({\j + 0.5*\i}, {-\i}) {\val};
      \fi
    }
  }

\end{tikzpicture}
\caption{The $Y$-frieze pattern generated from the column
$\begin{pmatrix}1 & 1 & 2 & 3 & 4\end{pmatrix}$.}
\label{fig:exampleY}
\end{figure}

We now explain explicitly how to recover a quiddity sequence of a Coxeter frieze pattern from the corresponding $Y$-frieze. Let
\[
(q_1,q_2,\ldots,q_n)
\]
be a quiddity sequence, with indices understood cyclically. The
entries in the first nonzero row of the $Y$-frieze are related to the
quiddity entries by
\[
y_i=q_iq_{i+1}-1.
\]
Hence, if
\[
(y_1,y_2,\ldots,y_n)
\]
denotes the first nonzero row of the $Y$-frieze, then the quiddity
sequence must satisfy
\[
q_iq_{i+1}=y_i+1
\]
for every $i$, where the indices are taken cyclically.

In general, this reconstruction need not be unique. Indeed, the
initial value $q_1$ is not determined a priori. It must be a positive
divisor of $y_1+1$, and for each possible choice of $q_1$ the
remaining entries are determined successively by
\[
q_{i+1}=\frac{y_i+1}{q_i}.
\]
A choice of $q_1$ gives a valid quiddity sequence precisely when all
the resulting entries are positive integers and the final cyclic
condition
\[
q_nq_1-1=y_n
\]
is satisfied. Thus, a single $Y$-frieze may, in principle, give rise
to more than one quiddity sequence.

For the $Y$-frieze in Figure~\ref{fig:exampleY}, the first nonzero row
is
\[
(1,2,5,3,3,1,4,9).
\]
Since
\[
y_1+1=2,
\]
there are two possible positive choices for the initial value,
namely $q_1=1$ and $q_1=2$. If $q_1=1$, then
\[
q_2=\frac{1+1}{1}=2,
\qquad
q_3=\frac{2+1}{2}=\frac{3}{2},
\]
so the latter choice does not produce an integral quiddity sequence.
Therefore we take $q_1=2$. The remaining entries are then obtained
successively as
\[
\begin{aligned}
q_2&=\frac{1+1}{2}=1,\\
q_3&=\frac{2+1}{1}=3,\\
q_4&=\frac{5+1}{3}=2,\\
q_5&=\frac{3+1}{2}=2,\\
q_6&=\frac{3+1}{2}=2,\\
q_7&=\frac{1+1}{2}=1,\\
q_8&=\frac{4+1}{1}=5.
\end{aligned}
\]
Finally, the cyclic closing condition is satisfied, since
\[
q_8q_1-1=5\cdot2-1=9=y_8.
\]
Consequently, the associated quiddity sequence is
\[
\begin{pmatrix}
2 & 1 & 3 & 2 & 2 & 2 & 1 & 5
\end{pmatrix}.
\]

Equivalently, the calculation can be checked directly from
\[
\begin{aligned}
(1,2,5,3,3,1,4,9)
&=
(2\cdot1-1,\,
  1\cdot3-1,\,
  3\cdot2-1,\,
  2\cdot2-1,\\
&\qquad
  2\cdot2-1,\,
  2\cdot1-1,\,
  1\cdot5-1,\,
  5\cdot2-1).
\end{aligned}
\]

Applying the same procedure to the other arithmetic $Y$-frieze
patterns of width $r\leq 5$, and considering all possible positive
divisors for the initial value, gives all quiddity sequences whose
associated Coxeter frieze patterns map to the given $Y$-frieze.
Accordingly, some $Y$-frieze patterns may correspond to more than
one quiddity sequence. The complete list of the quiddity sequences
obtained in this way is given in the Appendix.
\end{proof}

Note that in some instances, from a single Y-frieze pattern one can recover multiple quiddity sequences.
Motivated by this observation, we pose the following question.

\begin{question}\label{q:samemap}
When do two distinct Coxeter frieze patterns map to the same Y-frieze pattern?
\end{question}

\section{Connection between Coxeter and Y-frieze patterns}

In this section, we present a commutative diagram relating Coxeter and Y-frieze patterns via the map $p$,
together with two analogous ``extension'' operations.

Let the sequence of the initial row of a Coxeter frieze pattern $\mathcal{F}_{r}$ be $(a_m)_{m \in [1,r+3]}$, given by
\begin{equation}
  \begin{pmatrix} a_{1} & \cdots & a_{r+1} & a_{r+2} & a_{r+3} \end{pmatrix}.
\end{equation}

Consider the operation of inserting a $1$ between the $(r+2)$-nd and $(r+3)$-rd entries and adding $1$ to both of them.
Let $\mathcal{F}_{r+1}$ denote the Coxeter frieze pattern associated with the resulting initial row.
Under this operation, the sequence is transformed as
\[
  \begin{pmatrix} a_{1} & \cdots & a_{r+1} & a_{r+2} & a_{r+3} \end{pmatrix}
  \quad \longmapsto \quad
  \begin{pmatrix} a_{1} & \cdots & a_{r+1} & a_{r+2}+1 & 1 & a_{r+3}+1 \end{pmatrix}.
\]

By construction and Remark~\ref{rm:pasinZ}, the first $r$ entries in the first rows of
$p_{A_{r},S}(\mathcal{F}_{r})$ and 
$p_{A_{r+1},S}(\mathcal{F}_{r+1})$
coincide.
Therefore, by \emph{vertical knitting}, introduced in~\cite[1.2]{dSG2}, the corresponding Y-frieze patterns
have triangular regions related as shown in Figures~\ref{fig:r+1} and~\ref{fig:r}.

Moreover,
\begin{align*}
  y'_{1} &= a_{r+1}a_{r+2}-1, \\
  y'_{2} &= a_{r+2}a_{r+3}-1, \\
  y'_{3} &= a_{r+3}a_{1}-1, \\
  y_{1} &= a_{r+1}(a_{r+2}+1)-1 = y'_{1}+a_{r+1}, \\
  y_{2} &= a_{r+2}, \\
  y_{3} &= a_{r+3}, \\
  y_{4} &= a_{1}(a_{r+3}+1)-1 = y'_{3}+a_{1}.
\end{align*}

Furthermore, by the glide symmetry of Y-frieze patterns (Theorem~\ref{th:glref}), we obtain
\[
  x = y_{3} = a_{r+3}.
\]

Hence, the Y-frieze pattern $p_{A_{r+1},\mathbb{Z}_{>0}}(\mathcal{F}_{r+1})$ is generated by the initial column
\begin{equation}
  \gamma_{r+1} =
  \begin{pmatrix} \gamma_{r} & a_{r+3} \end{pmatrix},
\end{equation}
where $\gamma_{r}$ is the initial column of the Y-frieze pattern $p_{A_{r},S}(\mathcal{F}_{r})$.

The following commutative diagram summarizes the above discussion. It illustrates how frieze patterns of widths $r$ and $r+1$ are related to their corresponding Y-frieze patterns $\Gamma_{r}$ and $\Gamma_{r+1}$ via the map $p$, and shows how extension of Coxeter frieze patterns corresponds to extension of the initial column.

\begin{figure}[H]
  \begin{center}
  \begin{tikzcd}[row sep=huge, column sep=huge]
    \mathcal{F}_{r} \arrow[d, "p_{A_r,S}"] \arrow[r, hook, "\text{extend }(a_{m})"] 
      & \mathcal{F}_{r+1} \arrow[d, "p_{A_{r+1},S}"] \\
    \Gamma_{r} \arrow[r, hook, "\text{extend }\gamma_{r}"] 
      & \Gamma_{r+1}
  \end{tikzcd}
  \end{center}
  \caption{Commutative diagram illustrating how $\mathcal{F}$ and $\Gamma$ extend from width $r$ to $r+1$.}
  \label{fig:commutative}
\end{figure}
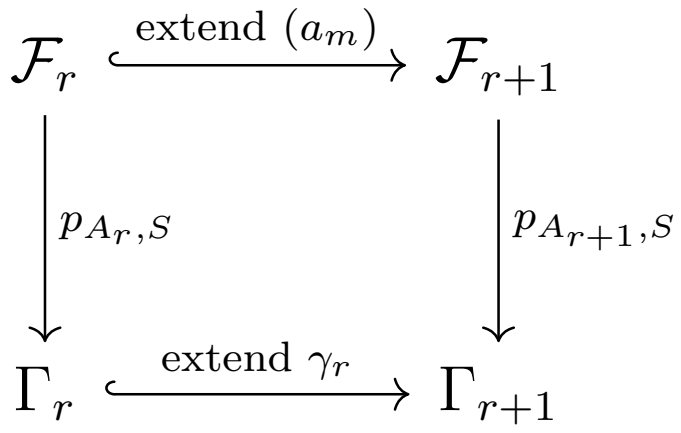

The following discussion provides further insight into the structure of Y-frieze patterns.

Henceforth, fix $S$ to be one of $\mathbb{R}_{>0}$, $\mathbb{Q}_{>0}$, or $\mathbb{Z}_{>0}$.

\begin{lemma}\label{lm:pinjectivity}
  When $r$ is even, the map $p_{A_{r},S}$ is injective.
\end{lemma}

\begin{proof}
  Suppose that for two Coxeter frieze patterns $\mathcal{F}_{r}$ and $\mathcal{F}'_{r}$, we have
  \begin{equation}\label{eq:pF=pF'}
    p_{A_{r},S}(\mathcal{F}_{r}) = p_{A_{r},S}(\mathcal{F}'_{r}).
  \end{equation}
  Denote this common Y-frieze pattern by $\Gamma_{r}$.

  Since $p_{A_{r},S}(\mathcal{F}_{r}) = \Gamma_{r}$, the pattern $\Gamma_{r}$ is generated by the first row of $\mathcal{F}_{r}$.
  Let $a_{i}$ be its $i$-th entry.
  Writing the entries of $\Gamma_{r}$ as $b_{i,j}$, we obtain
  \begin{equation}\label{eq:a1a2=P1}
    a_{i}a_{i+1} = b_{r,i+1} + 1 \quad (= P_{\Gamma_{r},i}).
  \end{equation}

  The quiddity sequence is periodic with period $r+3$, and once a single entry of the quiddity sequence is fixed, all subsequent entries are uniquely determined by \eqref{eq:a1a2=P1}.
  More explicitly, for $i \in \mathbb{N}_{\ge 2}$,
  \begin{equation}\label{eq:ai}
    a_{i} = a_{1}^{(-1)^{i-1}} \prod_{k=2}^{i} (b_{r,k}+1)^{(-1)^{i-k}}.
  \end{equation}

  By periodicity, we have $a_{1} = a_{r+4}$. Since $r$ is even, this yields
  \begin{align*}
    a_{1}
    &= a_{r+4} \\
    &= \frac{1}{a_{1}} \cdot \frac{(b_{r,2}+1)\cdots(b_{r,r+4}+1)}{(b_{r,3}+1)\cdots(b_{r,r+3}+1)} \\
    &= \frac{1}{a_{1}} \cdot (b_{r,1}+1)\frac{(b_{r,2}+1)\cdots(b_{r,r+2}+1)}{(b_{r,3}+1)\cdots(b_{r,r+3}+1)}.
  \end{align*}
  Therefore, $a_{1}$ is uniquely determined by
  \begin{equation}
    a_{1} = \sqrt{(b_{r,1}+1)\frac{(b_{r,2}+1)\cdots(b_{r,r+2}+1)}{(b_{r,3}+1)\cdots(b_{r,r+3}+1)}}.
  \end{equation}

  Hence, $\Gamma_{r}$ admits at most one quiddity sequence generating it.
  Consequently, there exists at most one Coxeter frieze pattern $\mathcal{F}_{r}$ satisfying \eqref{eq:pF=pF'}.
  Equivalently, $\mathcal{F}_{r} = \mathcal{F}'_{r}$.
  This proves the claim.
\end{proof}

Furthermore, the following holds for $S = \mathbb{Z}_{>0}$, regardless of whether $r$ is odd or even.

\begin{lemma}\label{lm:patmosttwo}
  Suppose that for some $i \in [1,r+3]$, the $i$-th entry in the first row of a Y-frieze pattern is one less than a prime number,
  equivalently, that $P_{\Gamma_{r},i}$ is prime.
Then there exist at most two Coxeter frieze patterns $\mathcal{F}_{r}$ such that
  \begin{equation}
    p_{A_{r},\mathbb{Z}_{>0}}(\mathcal{F}_{r}) = \Gamma_{r}.
  \end{equation}
\end{lemma}

\begin{proof}
  Let $P_{\Gamma_{r},i}$ be prime $p$.
  If $\Gamma_{r}$ admits a preimage under $p_{A_{r},\mathbb{Z}_{>0}}$, then the associated quiddity sequence $(a_{m})_{m \in [1,r+3]}$ must satisfy
  \[
    (a_{i}, a_{i+1}) = (1,p) \quad \text{or} \quad (p,1).
  \]
  Once a single entry of the quiddity sequence is fixed, all subsequent entries are uniquely determined by \eqref{eq:a1a2=P1}, and hence the entire
  quiddity sequence is uniquely determined. Therefore, there are at most two possible choices, and consequently at most two corresponding Coxeter frieze patterns.

\end{proof}

Noting Lemmas~\ref{lm:pinjectivity} and \ref{lm:patmosttwo}, we recover arguments that coincide with those in \cite[pp.~76]{dSG2}.

The following result is attributed in \cite{dSG2} to \cite[Remark~1.18]{SMG}.
\begin{proposition}
  Suppose that $r$ is even. If $p_{A_{r},\mathbb{Z}_{>0}}$ is surjective,
  then $p_{A_{r},\mathbb{Z}_{>0}}$ is bijective.
  Equivalently, if the first part of Conjecture~\ref{conj:pas} holds, then so does the second.
\end{proposition}

\begin{proof}
  This follows immediately from Lemma~\ref{lm:pinjectivity}.
\end{proof}

The following result is attributed in \cite{dSG2} to \cite[Lemma~7.5]{CH}.
\begin{proposition}
  Suppose that $r$ is odd. If $p_{A_{r},\mathbb{Z}_{>0}}$ is surjective,
  then each Y-frieze pattern has at most two elements in its preimage.
\end{proposition}

\begin{proof}
  By \cite[Lemma~7.5]{CH}, the first row of any Coxeter frieze pattern contains a consecutive pair equal to $(1,2)$, $(2,1)$, or $(3,1)$.
  Hence, by surjectivity of $p_{A_{r},\mathbb{Z}_{>0}}$, any Y-frieze pattern must have an entry equal to $1$ or $2$ in its first row.
  The claim now follows immediately from Lemma~\ref{lm:patmosttwo}.
\end{proof}

\section{Future Work}

In this section, we discuss several possible directions for future research arising from the results of this paper.

\subsection{Generalization of the identity in Theorem~\ref{prop:P=gamma+1}}

In Section~2, we assumed only that the entries of the Y-frieze pattern are closed in $\mathbb{R}_{>0}$, without imposing the arithmetic condition. It is therefore natural to ask whether an identity analogous to Theorem~\ref{prop:P=gamma+1} can be established in a more general setting.

In particular, by extending the arguments developed in this paper, one may hope to obtain an invariant-like property for Y-systems associated with certain classes of quivers. A systematic investigation of this question from the perspective of cluster algebras is left for future work.

\subsection{A multiplicative analogue of the Egyptian fraction problem}

Another possible direction is suggested by Theorem~\ref{prop:P=gamma+1}. The classical Egyptian fraction problem concerns the decomposition of a rational number into a sum of unit fractions, i.e., fractions of the form $1/n$ with $n\in\mathbb{Z}_{>0}$. In contrast, Theorem~\ref{prop:P=gamma+1} naturally leads to a multiplicative analogue, in which one considers representations of the form

$$
\prod_i\left(1+\frac{1}{a_i}\right)=n,
$$
allowing repeated entries but imposing a prescribed bound on the number of factors.

The arithmetic structure of such multiplicative representations appears to be considerably less studied than that of their additive counterparts. It would therefore be interesting to investigate whether Y-frieze patterns, and more generally Y-systems, provide a natural framework for studying this class of multiplicative Diophantine problems.

\subsection{A general proof of A.~de St.~Germain's conjecture and further properties of Y-frieze patterns}

In this paper, we developed a reasonably efficient computational method for enumerating the columns of arithmetic Y-frieze patterns. It would be interesting to use this method to investigate further structural properties of Y-frieze patterns that are not yet understood, with the ultimate goal of obtaining a proof of A.~de St.~Germain's conjecture in full generality.

Recall that the map $p_{A_r,\mathbb{Z}_{>0}}$ essentially takes the second row of a Coxeter frieze pattern and maps it to the first row of a Y-frieze pattern. While the first row of Coxeter frieze patterns is known to have a natural correspondence with triangulations of polygons, the geometric interpretation of the subsequent rows, beginning with the second row, remains less well understood.

It would therefore be of interest to investigate whether the rows of Coxeter frieze patterns admit analogous geometric interpretations, and in particular to clarify the geometric structure underlying the second row and its correspondence with Y-frieze patterns.

\section*{Conclusion}
In this paper, I have examined the structure of $Y$-frieze patterns of Dynkin
type $A_r$ from both combinatorial and algebraic perspectives.

My analysis shows that local data, in the form of a single column, governs
global properties of the pattern through explicit identities and constraints.
In particular, I derived identities relating adjacent columns and used them
to obtain effective bounds on the entries of arithmetic $Y$-frieze patterns.

These bounds enabled a complete classification of arithmetic $Y$-frieze
patterns for $r \leq 5$, confirming the conjecture of A.~de~St.~Germain in
these cases.

Beyond the classification results, I clarified the relationship between
Coxeter and $Y$-frieze patterns via the map $p_{A_r,S}$, showing that
surjectivity implies injectivity when $r$ is even, and that the size of the
fibers is tightly controlled when $r$ is odd. These results suggest that the
correspondence between Coxeter and $Y$-frieze patterns is governed by strong
rigidity phenomena.

A natural next step is to establish the reversibility of the column extension
procedure over $\mathbb{Z}_{>0}$. Such a result would provide a conceptual
explanation for the observed finiteness and would resolve the conjecture in
full generality.

\clearpage
\appendix

\section{All Possible Columns for Row Number 5}
\label{app:columns-r5}

This appendix lists all possible columns arising in arithmetic $Y$-friezes
with $r=5$ rows. Each tuple
\[
(a_1,a_2,a_3,a_4,a_5)
\]
represents a column of the frieze. The complete list consists of $120$
columns.

\begin{longtable}{@{}c@{\qquad}c@{\qquad}c@{\qquad}c@{}}
\label{tab:all-columns-r5}\\[2mm]
\endfirsthead

\multicolumn{4}{c}{\tablename\ \thetable{} -- continued from previous page}\\[2mm]
\endhead

\endfoot
\endlastfoot

$(1,1,2,3,4)$ &
$(1,1,2,6,7)$ &
$(1,1,4,5,3)$ &
$(1,1,4,15,8)$ \\

$(1,1,6,14,5)$ &
$(1,2,3,2,3)$ &
$(1,2,3,4,5)$ &
$(1,2,3,8,9)$ \\

$(1,2,6,7,4)$ &
$(1,2,6,21,11)$ &
$(1,2,9,5,2)$ &
$(1,2,9,20,7)$ \\

$(1,2,15,24,5)$ &
$(1,3,8,3,2)$ &
$(1,3,8,9,5)$ &
$(1,3,20,14,3)$ \\

$(1,4,5,3,4)$ &
$(1,4,5,6,7)$ &
$(1,4,15,8,3)$ &
$(1,4,15,32,11)$ \\

$(1,4,25,39,8)$ &
$(1,6,14,5,3)$ &
$(1,6,14,15,8)$ &
$(1,6,35,24,5)$ \\

$(1,8,27,14,5)$ &
$(2,1,1,2,3)$ &
$(2,1,1,4,5)$ &
$(2,1,2,3,2)$ \\

$(2,1,2,9,5)$ &
$(2,1,3,8,3)$ &
$(2,3,2,1,2)$ &
$(2,3,2,2,3)$ \\

$(2,3,2,3,4)$ &
$(2,3,2,6,7)$ &
$(2,3,4,5,3)$ &
$(2,3,4,15,8)$ \\

$(2,3,6,14,5)$ &
$(2,3,8,3,1)$ &
$(2,3,8,15,4)$ &
$(2,3,14,20,3)$ \\

$(2,5,9,2,1)$ &
$(2,5,9,8,3)$ &
$(2,5,24,15,2)$ &
$(2,7,20,9,2)$ \\

$(2,9,5,2,3)$ &
$(2,9,5,4,5)$ &
$(2,9,20,7,2)$ &
$(2,9,20,35,9)$ \\

$(2,9,35,48,7)$ &
$(2,15,24,5,2)$ &
$(2,15,24,20,7)$ &
$(2,15,64,39,5)$ \\

$(2,21,55,24,5)$ &
$(3,2,1,1,2)$ &
$(3,2,1,2,3)$ &
$(3,2,1,4,5)$ \\

$(3,2,2,3,2)$ &
$(3,2,2,9,5)$ &
$(3,2,3,2,1)$ &
$(3,2,3,8,3)$ \\

$(3,2,5,9,2)$ &
$(3,5,4,1,1)$ &
$(3,5,4,3,2)$ &
$(3,5,14,6,1)$ \\

$(3,8,3,1,2)$ &
$(3,8,3,2,3)$ &
$(3,8,3,4,5)$ &
$(3,8,9,5,2)$ \\

$(3,8,9,20,7)$ &
$(3,8,15,4,1)$ &
$(3,8,15,24,5)$ &
$(3,8,27,35,4)$ \\

$(3,14,20,3,1)$ &
$(3,14,20,15,4)$ &
$(3,14,55,32,3)$ &
$(3,20,14,3,2)$ \\

$(3,20,14,9,5)$ &
$(3,20,49,20,3)$ &
$(3,32,55,14,3)$ &
$(4,3,2,1,1)$ \\

$(4,3,2,3,2)$ &
$(4,3,5,4,1)$ &
$(4,7,6,2,1)$ &
$(4,15,8,3,2)$ \\

$(4,15,8,9,5)$ &
$(4,15,20,14,3)$ &
$(4,35,27,8,3)$ &
$(5,4,1,1,2)$ \\

$(5,4,1,2,3)$ &
$(5,4,3,2,1)$ &
$(5,4,3,8,3)$ &
$(5,4,5,9,2)$ \\

$(5,9,2,1,2)$ &
$(5,9,2,2,3)$ &
$(5,9,8,3,1)$ &
$(5,9,8,15,4)$ \\

$(5,9,14,20,3)$ &
$(5,14,6,1,1)$ &
$(5,14,6,3,2)$ &
$(5,14,27,8,1)$ \\

$(5,24,15,2,1)$ &
$(5,24,15,8,3)$ &
$(5,24,35,6,1)$ &
$(5,24,55,21,2)$ \\

$(5,39,64,15,2)$ &
$(7,6,2,1,1)$ &
$(7,6,2,3,2)$ &
$(7,6,5,4,1)$ \\

$(7,20,9,2,1)$ &
$(7,20,9,8,3)$ &
$(7,20,24,15,2)$ &
$(7,48,35,9,2)$ \\

$(8,15,4,1,1)$ &
$(8,15,4,3,2)$ &
$(8,15,14,6,1)$ &
$(8,39,25,4,1)$ \\

$(9,8,3,2,1)$ &
$(9,35,20,9,2)$ &
$(11,21,6,2,1)$ &
$(11,32,15,4,1)$

\end{longtable}

The possible columns of a $Y$-frieze of width $5$ are listed above.
From these columns, one obtains the complete $Y$-frieze patterns below;
for each pattern, we also indicate the corresponding quiddity sequence(s).

\newcommand{\yfrieze}[5]{\begin{tikzpicture}[
    baseline=(current bounding box.center),
    x=1.35em,
    y=1.55em,
    every node/.style={
        inner sep=0pt,
        minimum width=1.35em,
        align=center
    }
]

    \foreach \x [count=\i from 0] in {#1}
        \node at (\i,0) {$\x$};

    \foreach \x [count=\i from 0] in {#2}
        \node at ({\i+0.5},-1) {$\x$};

    \foreach \x [count=\i from 0] in {#3}
        \node at ({\i+1},-2) {$\x$};

    \foreach \x [count=\i from 0] in {#4}
        \node at ({\i+1.5},-3) {$\x$};

    \foreach \x [count=\i from 0] in {#5}
        \node at ({\i+2},-4) {$\x$};

\end{tikzpicture}}

\newcommand{\quiddity}[1]{\[
\left(#1\right)
\]
}

\begin{center}

\[
\left(2,1,3,2,2,2,1,5\right)
\quad\longrightarrow\quad
\yfrieze
{1,2,5,3,3,1,4,9}
{1,9,14,8,2,3,35,8}
{2,20,27,3,2,20,27,3}
{3,35,8,1,9,14,8,2}
{4,9,1,2,5,3,3,1}
\]

\[
\left(2,1,3,2,3,1,2,4\right)
\quad\longrightarrow\quad
\yfrieze
{1,2,5,5,2,1,7,7}
{1,9,24,9,1,6,48,6}
{2,35,35,2,2,35,35,2}
{6,48,6,1,9,24,9,1}
{7,7,1,2,5,5,2,1}
\]

\[
\left(2,1,3,3,1,3,1,4\right)
\quad\longrightarrow\quad
\yfrieze
{1,2,8,2,2,2,3,7}
{1,15,15,3,3,5,20,6}
{4,24,14,2,4,24,14,2}
{5,20,6,1,15,15,3,3}
{3,7,1,2,8,2,2,2}
\]

\[
\left(2,1,3,3,2,1,3,3\right)
\quad\longrightarrow\quad
\yfrieze
{1,2,8,5,1,2,8,5}
{1,15,39,4,1,15,39,4}
{4,64,25,1,4,64,25,1}
{15,39,4,1,15,39,4,1}
{8,5,1,2,8,5,1,2}
\]

\[
\left(2,1,3,4,1,2,2,3\right)
\quad\longrightarrow\quad
\yfrieze
{1,2,11,3,1,3,5,5}
{1,21,32,2,2,14,24,4}
{6,55,15,1,6,55,15,1}
{14,24,4,1,21,32,2,2}
{5,5,1,2,11,3,1,3}
\]

\[
\left(2,1,4,1,3,2,1,4\right)
\quad\longrightarrow\quad
\yfrieze
{1,3,3,2,5,1,3,7}
{2,8,5,9,4,2,20,6}
{3,9,14,5,3,9,14,5}
{2,20,6,2,8,5,9,4}
{3,7,1,3,3,2,5,1}
\]

\[
\left(1,2,2,2,2,2,1,6\right),
\qquad
\left(2,1,4,1,4,1,2,3\right)
\quad\longrightarrow\quad
\yfrieze
{1,3,3,3,3,1,5,5}
{2,8,8,8,2,4,24,4}
{3,15,15,3,3,15,15,3}
{4,24,4,2,8,8,8,2}
{5,5,1,3,3,3,3,1}
\]

\[
\left(1,2,2,2,3,1,2,5\right)
\quad\longrightarrow\quad
\yfrieze
{1,3,3,5,2,1,9,4}
{2,8,14,9,1,8,35,3}
{3,27,20,2,3,27,20,2}
{8,35,3,2,8,14,9,1}
{9,4,1,3,3,5,2,1}
\]

\[
\left(1,2,2,3,1,3,1,5\right)
\quad\longrightarrow\quad
\yfrieze
{1,3,5,2,2,2,4,4}
{2,14,9,3,3,7,15,3}
{6,20,8,2,6,20,8,2}
{7,15,3,2,14,9,3,3}
{4,4,1,3,5,2,2,2}
\]

\[
\left(1,2,2,4,1,2,2,4\right),
\qquad
\left(2,1,4,2,2,1,4,2\right)
\quad\longrightarrow\quad
\yfrieze
{1,3,7,3,1,3,7,3}
{2,20,20,2,2,20,20,2}
{9,49,9,1,9,49,9,1}
{20,20,2,2,20,20,2,2}
{7,3,1,3,7,3,1,3}
\]

\[
\left(2,1,4,3,1,2,3,2\right)
\quad\longrightarrow\quad
\yfrieze
{1,3,11,2,1,5,5,3}
{2,32,21,1,4,24,14,2}
{15,55,6,1,15,55,6,1}
{24,14,2,2,32,21,1,4}
{5,3,1,3,11,2,1,5}
\]

\[
\left(2,1,5,1,2,3,1,3\right)
\quad\longrightarrow\quad
\yfrieze
{1,4,4,1,5,2,2,5}
{3,15,3,4,9,3,9,4}
{8,8,5,5,8,8,5,5}
{3,9,4,3,15,3,4,9}
{2,5,1,4,4,1,5,2}
\]

\[
\left(2,1,5,1,3,1,3,2\right)
\quad\longrightarrow\quad
\yfrieze
{1,4,4,2,2,2,5,3}
{3,15,7,3,3,9,14,2}
{8,20,6,2,8,20,6,2}
{9,14,2,3,15,7,3,3}
{5,3,1,4,4,2,2,2}
\]

\[
\left(1,2,3,1,4,1,2,4\right)
\quad\longrightarrow\quad
\yfrieze
{1,5,2,3,3,1,7,3}
{4,9,5,8,2,6,20,2}
{5,14,9,3,5,14,9,3}
{6,20,2,4,9,5,8,2}
{7,3,1,5,2,3,3,1}
\]

\[
\left(1,2,3,3,1,2,3,3\right)
\quad\longrightarrow\quad
\yfrieze
{1,5,8,2,1,5,8,2}
{4,39,15,1,4,39,15,1}
{25,64,4,1,25,64,4,1}
{39,15,1,4,39,15,1,4}
{8,2,1,5,8,2,1,5}
\]

\[
\left(1,2,4,1,3,1,3,3\right)
\quad\longrightarrow\quad
\yfrieze
{1,7,3,2,2,2,8,2}
{6,20,5,3,3,15,15,1}
{14,24,4,2,14,24,4,2}
{15,15,1,6,20,5,3,3}
{8,2,1,7,3,2,2,2}
\]

\[
\left(1,3,1,4,1,3,1,4\right)
\quad\longrightarrow\quad
\yfrieze
{2,2,3,3,2,2,3,3}
{3,5,8,5,3,5,8,5}
{4,9,9,4,4,9,9,4}
{5,8,5,3,5,8,5,3}
{3,3,2,2,3,3,2,2}
\]

\end{center}

\section{Python Code}
\label{app:python-code}

The following Python program was used to generate the list of possible
columns in Appendix~\ref{app:columns-r5} and to identify the cyclic
columns.  The function \texttt{generate\_solutions} recursively generates
all columns satisfying the $Y$-diamond rule, while
\texttt{find\_cycles} detects the columns belonging to cycles.

\begin{lstlisting}[
    caption={Python implementation for generating possible columns and detecting cycles},
    label={lst:python-cyclic-columns}
]
import time
from math import gcd


def generate_solutions(r, max_entries):
    solutions = {}  # dictionary of column (g) -> succeeding column (h)

    def search(g, h):
        depth = len(g)

        if depth == r:
            if (h[-1] + 1) % g[-1] == 0:
                # checks if last entry of h satisfies the Y-diamond rule
                h += [(h[-1] + 1) // g[-1]]
                solutions[tuple(g)] = tuple(h[1:])
            return

        if depth == 0:
            # first entry of g
            for a in range(1, max_entries[0] + 1):
                search([a], [0])
            return

        A = g[-1]       # left entry of the diamond
        B = h[-1] + 1   # upper entry of the diamond + 1

        max_value = (A + 1) * max_entries[depth]  # Lemma 3.3
        step = A // gcd(A, B)
        first = max(1, step - 1)

        for C in range(first, max_value + 1, step):
            # lower entry of the diamond
            D = B * (C + 1) // A  # right entry of the diamond
            search(g + [C], h + [D])

    search([], [])
    return solutions


def find_cycles(solutions):
    columns = []

    for start in solutions.keys():
        if start in columns:
            continue

        current = start
        visited = []

        while current in solutions.keys():
            if current in visited:
                columns.extend(visited)
                break

            visited.append(current)
            current = solutions[current]

    return columns


if __name__ == "__main__":
    old = time.time()

    r = 5
    # number of rows

    max_entries = [
        2 ** i - 1
        for i in range(r, 0, -1)
    ]

    print("r =", r)
    print()

    solutions = generate_solutions(r, max_entries)
    columns = find_cycles(solutions)

    print("Number of cyclic columns:", len(columns))
    print("All cyclic columns:", sorted(columns))
    print()

    print("Time:", time.time() - old)
\end{lstlisting}

The search is based on the upper bounds in Lemma~\ref{lm:maxf2f3f4}.
More precisely, suppose that the current column is
\[
g=(g_1,\ldots,g_d),
\]
and put $A=g_d$.  When $g$ is extended by a new entry $C$, 
Lemma~\ref{lm:maxf2f3f4} gives an upper bound of the form
\[
C\leq (A+1)\left(2^{r-d}-1\right).
\]
Thus, the quantities stored in \texttt{max\_entries} are not themselves
the upper bounds for the entries being searched.  Rather, they are the
multiplicative factors in the upper bounds supplied by
Lemma~\ref{lm:maxf2f3f4}.  This explains the definition
\[
\texttt{max\_entries[d]}=2^{r-d}-1
\]
and the subsequent computation
\[
\texttt{max\_value}
=(A+1)\,\texttt{max\_entries[d]}
\]
in the program.

At each step, the new entry $C$ and the corresponding entry $D$ in
the successor column are related by the $Y$-diamond rule.  Writing
\[
A=g_d,\qquad B=h_d+1,
\]
this rule gives
\[
D=\frac{B(C+1)}{A}.
\]
The program therefore constructs a directed graph whose vertices are
the possible columns and whose directed edges record the successor
relation between columns.  The divisibility condition imposed when
the depth reaches $r$ ensures that the final entry of the successor
column is an integer, so that the $Y$-diamond rule can be continued
through the whole width.

It remains to determine which of the columns generated in this way
occur in closed $Y$-friezes.  Since a closed $Y$-frieze is periodic in
the horizontal direction, its successive columns eventually repeat.
Equivalently, the corresponding sequence of columns contains a
directed cycle
\[
g^{(1)}\longrightarrow g^{(2)}
\longrightarrow\cdots\longrightarrow g^{(m)}
\longrightarrow g^{(1)}.
\]
Moreover, $Y$-frieze patterns have the glide-reflection symmetry, so
the columns occurring before the repeated part are determined by the
same closed pattern.  Consequently, the columns of a closed
$Y$-frieze are detected by following the successor relation until a
column is repeated.  This is precisely what \texttt{find\_cycles}
does: for each possible starting column, it repeatedly replaces the
current column by its successor and records the columns encountered
until a previously visited column is reached.  The resulting repeated
sequence identifies the closed $Y$-frieze pattern, and the collection
of all such sequences gives all cyclic columns generated by the
search.

\end{document}